\documentclass[11pt]{amsart}
\usepackage{amssymb}
\usepackage{amsthm}
\usepackage{tikz}  
\newtheorem{theorem}{Theorem}[section]

\newtheorem{lemma}[theorem]{Lemma}

\theoremstyle{definition}
\newtheorem{definition}[theorem]{Definition}

\theoremstyle{remark}

\newtheorem{conjecture}{\bf Conjecture }
\numberwithin{equation}{section}
\newcommand{\girth}{\operatorname{girth}}

\def\3{{|\!|\!|}}

\begin{document}
\title[A countable Borel equivalence relation strictly
between $E_0$ and $\mathbb R^{\mathbb N}/l^1$]{ A countable Borel equivalence relation strictly
between $E_0$ and $\mathbb R^{\mathbb N}/l^1$}
\author{Yang Zheng}
\address{School of Mathematical Sciences and LPMC, Nankai University, Tianjin, 300071, P.R.China}
\email{logicyangz@nankai.edu.cn }

\subjclass[2020]{03E15, 22A05, 22D05, 22E15, 46A16}
\keywords{Borel reduction; TSI Polish group; equivalence relation}

\begin{abstract}
In this article, we construct a countable Borel equivalence relation $F$ such that $E_0<_B F<_B\mathbb R^{\mathbb N}/l^1$. This proves that there is no dichotomy result below $\mathbb R^{\mathbb N}/l^1$.
\end{abstract}

\maketitle

\section{Introduction}
A topological space is {\it Polish} if it is separable and completely metrizable. For more details in descriptive set theory, we refer to~\cite{KEchris}. It is an important application of descriptive set theory to study equivalence relations by using Borel reducibility.
Given two Borel equivalence relations $E$ and $F$ on Polish spaces $X$ and $Y$ respectively, recall that $E$ is {\it Borel reducible} to $F$, denoted $E\leq_B F$, if there exists a Borel map $\theta:X\rightarrow Y$ such that for all $x,y\in X$,
$$xEy\Longleftrightarrow\theta(x)F\theta(y).$$
We denote $E\sim_B F$ if both $E\leq_B F$ and $F\leq_B E$, and denote $E<_B F$ if $E\leq_B F$ and $F\nleq_B E$. We refer to~\cite{gao} for background on Borel reducibility.

The theory of Borel reducibility provides a good framework for the classification problems in many fields of mathematics. In the process of this development it was  recognized that orbit equivalence relations are the most important class of equivalence relations. We say a topological group is {\it Polish} if its underlying topology is Polish. For any group $G$, we denote by $1_G$ the identity element of $G$.
Given a Polish group $G$ and a Polish space $X$, an Borel action of $G$ on $X$, denoted by $G\curvearrowright X$, is a Borel map $a:G\times X\to X$ satisfying that (i) $a(1_G,x)=x$; (ii) $a(gh,x)=a(g,a(h,x))$ for $g,h\in G$ and $x\in X$. 
Throughout this article, we write $gx$ in place of $a(g,x)$ for the sake of brevity. For each $x\in X$, the {\it $G$-orbit} of $x$, denoted by $[x]$ or $Gx$, is the set $\{gx:g\in G\}$. The {\it orbit equivalence relation}, denoted by $E_G^X$, is defined as
$$xE_G^Xy\iff[x]=[y]\iff\exists g\in G\,(gx=y).$$

We say that a Borel equivalence relation $E$ on $X$ is  {\it countable} if  every
$E$-equivalence class is countable. All countable Borel equivalence relations
are orbit equivalence relations of countable group actions.
Let $E$ be a countable Borel equivalence relation. Then we can find  a countable discrete group $\Lambda$ and a Borel action of $\Lambda$ on $X$ such that $E=E_{\Lambda}^X$~(Feldman–Moore Theorem~\cite[Theorem 7.1.4]{gao}).

From the definition of Borel reducibility,  we can regard $\leq_B $ as a pre-order~(reflexive and transitive order) on Borel equivalence relations.
In the beginning the structure of $\leq_B$ is quite simple.  Given any Polish space $X$, the id$(X)$
 denotes the identity relation on $X$. 
Let $n$ be any space of finite cardinality $n$.
We say that a Borel equivalence relation $E$ is  {\it smooth} if $E\leq_B{\text {id}}(\mathbb R)$. If  $E$ is smooth then either
$E\sim_B {\text {id}}(\mathbb R)$, or $E\sim_B {\text {id}}(\mathbb N)$, or for some finite $n\in\omega, E\sim_B {\text{id}(n)}$~(see Exercise 5.4.2 of~\cite{gao}). 
The first non-trivial theorem concerning the order $\leq_B$
is the Silver Dichotomy (see~\cite[Theorem 5.3.5 ]{gao}) which asserts that any Borel equivalence relation on a Polish space has either countably many or else
perfectly many equivalence classes.
 This implies that
$${\text {id}}(1)<_B {\text {id}}(2) <_B {\text {id}}(3)<_B \cdots<_B {\text {id}}(\mathbb N)<_B {\text {id}}(\mathbb R)$$
is an initial segment of $\leq_B$ and ${\text {id}}(\mathbb R)\leq_B E$ for any non-smooth Borel equivalence relation $E$. The equivalence relation $E_0$ is the relation of eventual agreement on $2^\omega$, that
is, it is defined by
$$(x,y)\in E_0\iff\exists m\,\forall n\geq m\, (x(n)= y(n)).$$
Glimm–Effros dichotomy theorem~(\cite[Theorem 6.3.1]{gao}) asserts that for any Borel equivalence relation $E$,  either $E$ is smooth or else $E_0\leq_B E$. This implies that
$${\text {id}}(1)<_B {\text {id}}(2) <_B {\text {id}}(3)<_B \cdots<_B {\text {id}}(\mathbb N)<_B {\text {id}}(\mathbb R)<_B E_0$$
is an initial segment of $\leq_B$.

The equivalence relation $\mathbb R^{\mathbb N}/{l_1}$(It is also written as $E_2$) on $\mathbb R^{\mathbb N}$ is defined by
$$(x,y)\in\mathbb R^{\mathbb N}\iff \sum_{n=1}^{+\infty}|x(n)-y(n)|<+\infty.$$

A long open question is that
$${\text {id}}(1)<_B {\text {id}}(2) <_B {\text {id}}(3)<_B \cdots<_B {\text {id}}(\mathbb N)<_B {\text {id}}(\mathbb R)<_B E_0<_B \mathbb R^{\mathbb N}/{l_1}$$
 whether it is an initial segment of $\leq_B$. 
\begin{conjecture}[\cite{l1}]\label{ee}
 Let $E$ be a Borel equivalence relation. If $E\leq_B\mathbb R^{\mathbb N}/{l_1}$, then
$E\leq_B E_0$ or $E\sim_B\mathbb R^{\mathbb N}/{l_1}$. 
\end{conjecture}
 Hjorth~(\cite{cou}) very nearly verified this conjecture.  Let $E$ be a Borel equivalence relation. If $E\leq_B\mathbb R^{\mathbb N}/{l_1}$, then
$E$ is Borel reducible to some countable Borel equivalence relation or $E\sim_B\mathbb R^{\mathbb N}/{l_1}$. 
 
In this paper, we provide a negative answer to Conjecture~\ref{ee}.
\begin{theorem}
There is a countable Borel equivalence relation $F$ such that $E_0<_B F<_B\mathbb R^{\mathbb N}/l^1$.
\end{theorem}

\section{The proof of main theorem}
In this section, we prove Theorem~1. The main idea of its proof comes from the Reference~\cite{AGS}. We first review some basic concepts of graph theory. We  refer to~\cite{Gross}.

A graph  $G$
consists of a set  $V(G)$  of vertices and a set  $E(G)$  of edges.  Our graphs will
be unoriented.

A \emph{path} $p$ in $G$ will mean a sequence
$(v_0,e_1,v_1,e_2,v_2,\ldots,v_n)$, such that $v_i \in V(G)$,
$e_i \in E(G)$ and each $e_i$ is an edge between $v_{i-1}$ and $v_i$.
We denote $E(p)=(e_1,e_2,\ldots,e_n)$ the sequence of edges of $p$.
We also write $\ell(p)=n$ for the \emph{length} of the path $p$.

A path $l=(v_0,e_1,v_1,e_2,v_2,\ldots,v_n)$ is called a \emph{loop},
if $v_0=v_n$ and $n>0$ (i.e.\ we don't consider one vertex as a loop).
The loop $l$ is called \emph{simple}, if there are no repeated vertices
or edges, i.e.\ the vertices $v_0,\ldots,v_{n-1}$ are all different
and the same holds for the edges $e_1,\ldots,e_n$.
The \emph{girth} of a graph $G$ is the length of a shortest simple loop, i.e.,
$$\mbox{girth}(G)=\min\{\ell(p):p \mbox{ is a simple loop}\}.$$

For two different  vertices  $u$  and  $v$, we say $u$ and $v$ are {\it connected} if there  is  a
path  from  $u$  to  $v$.  We call $G$ {\it connected} if
every pair of different vertices are connected. 
The  ``graph distance" between two different vertices $u$ and $v$ of a connected graph $G$  is  defined to be
the length of the shortest path between them. We denote it by $d_G(u,v)$. We consider $d_G(u,u)$ to be $0$.

Let $A=\{a,b\}$, where $a$ and $b$ are different alphabet.
And let $A^{-1}=\{a^{-1},b^{-1}\}$ be a disjoint
copy of $S$.
Put $\overline{A}=A\cup A^{-1}\cup\{\emptyset\}$.
We use the notational convention that $(s^{-1})^{-1}=s$ for $s\in A$
and $\emptyset^{-1}=\emptyset$.

Let $W(A)$ be the set of words over the alphabet $\overline{A}$.
A word $w\in W(A)$ is {\it{irreducible}} if $w=\emptyset$ or else
$w=c_0\cdots c_n$, where for any $i$, $c_i\ne \emptyset$ and
$c_{i+1}\ne c_i^{-1}$. Let $\mathbb F_2$ be the set of
irreducible words. For $w\in W(A)$, we denote by
$|w|$ the length of $w$. In particular, $|\emptyset|=0$. For each $w\in W(A)$
{\it{the reduced word}} for $w$, denoted $w'$, is the unique
irreducible word obtained by successively replacing any occurrence
of $cc^{-1}$ in $w$ by $\emptyset$ and eliminating $\emptyset$ from any occurrence
of the form $c_i\emptyset c_j$, where at least one of $c_i$ and $c_j$
is nonempty. We can turn $\mathbb{F}_2$ into a group, which is
called the {\it{free group}} on $S$, by defining $w\cdot u=(wu)'$
where $wu$ is the concatenation of words $w$ and $u$.
\subsection{Cayley graph $G_n$}
 Let $\Gamma=\mathbb F_2$ and $H$ a normal subgroup of $\Gamma$. Define Cayley graph $G=\mathcal{C}_{\{a,b\}}(\Gamma/H)$ by: $V(G)=\Gamma/H$ and $E(G)=\{(u,s):u\in\Gamma/H,s\in\{a,b\}\}$.  We  abbreviate  ${u\overline{s}}$
for  $usH$.
 The $e=(u,s)$ is an  edge between $u$
and $u\overline{s}$, oriented from $u$
to $u\overline{s}$.
We write $u\overset{s}{\longrightarrow}u\overline{s}$.

Let $u_0=gH$.
Each path $(u_0,e_1,u_1,e_2,u_2,\ldots,u_m)$(suppose $u_i\neq u_j(i\neq j)$) can induce a word $c_1c_2\cdots c_m\in W(S)$ such that 
$$c_i=\left\{\begin{array}{ll}s, & e_i=(u_{i-1},s),\cr s^{-1}, & \mbox{otherwise},\end{array}\right.\mbox{ and }gc_1c_2\cdots c_mH=u_m$$ where $s\in\{a,b\}$.  Conversely, given a word $c_1c_2\cdots c_m\in \Gamma$($c_i\in\{a,b,a^{-1},b^{-1}\}$), we can define a path $(u_0,e_1,u_1,e_2,u_2,\ldots,u_m)$ with 
$u_0=H$,$u_i=c_1c_2\cdots c_iH(i\geq 1)$ and 
$$e_i=\left\{\begin{array}{ll}(u_{i-1},c_i), & c_i\in\{a,b\},\cr(u_{i},c_i^{-1}), & c_i\in\{a^{-1},b^{-1}\}.\end{array}\right.$$
This implies that $d_G(u,v)=\min\{|{g}|:gH=u^{-1}v\}$ for $u,v\in\Gamma/H$.

Set \(\Gamma_0=\Gamma\) and
\(\Gamma_{n+1}=\langle h^2:h\in\Gamma_n\rangle\). 
It is clear that $\Gamma_n$ is 
normal in $\Gamma$.  
Denote $Q_n=\Gamma/\Gamma_n$,
  write $G_n$ for its Cayley
graph $\mathcal{C}_{\{a,b\}}(Q_n)$ and $d_n$ for the graph distance,
$$
d_n(u,v)=\min\{|{g}|:g\Gamma_n=u^{-1}v\}.
$$ It is clear that $|E(G_n)|=2|V(G_n)|$.
The graph $G_0$ is figure 0 and $G_1$ is figure 1.
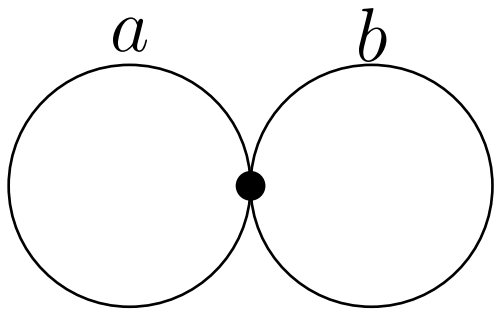
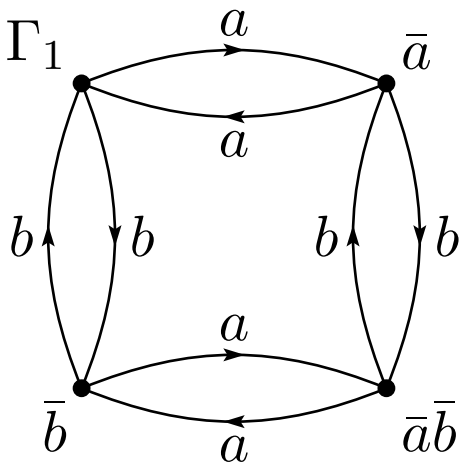
\begin{figure}[htbp]
  \centering
  \begin{tikzpicture}[line width=0.5pt]
    \draw (-0.8,0) circle (0.8);
    \draw ( 0.8,0) circle (0.8);
    \fill (0,0) circle (2.8pt);
    \node at (-0.8,1) {\Large $a$};
    \node at ( 0.8,1) {\Large $b$};
    \node at (0,-2) {$G_0$: figure 0};

    \begin{scope}[xshift=4.6cm]
      \begin{scope}[scale=0.56,every node/.style={inner sep=2.5pt}]
        \coordinate (O)  at (-1.8, 1.8);
        \coordinate (A)  at ( 1.8, 1.8);
        \coordinate (AB) at ( 1.8,-1.8);
        \coordinate (B)  at (-1.8,-1.8);

        \foreach \p/\q/\s/\pos/\ang in {
          O/A/a/above/0,    A/O/a/below/180,
          A/AB/b/right/-90, AB/A/b/left/90,
          AB/B/a/below/180, B/AB/a/above/0,
          B/O/b/left/90,    O/B/b/right/-90}{
          \draw (\p) to[bend left=22]
            coordinate[midway] (M) node[midway,\pos] {$\s$} (\q);
          \fill[shift={(M)},rotate=\ang]
            (3.6pt,0) -- (-3.6pt,2.2pt)
            -- (-2.2pt,0) -- (-3.6pt,-2.2pt) -- cycle;
        }

        \foreach \p in {O,A,AB,B}
          \fill (\p) circle (3pt);
        \node[above left]  at (O)  {$\Gamma_1$};
        \node[above right] at (A)  {$\bar a$};
        \node[below right] at (AB) {$\bar a\bar b$};
        \node[below left]  at (B)  {$\bar b$};
      \end{scope}
      \node at (0,-2) {$G_1$: figure 1};
    \end{scope}
  \end{tikzpicture}
\end{figure}
\subsection{Covering graph: $\mathbb Z/2$-homology case. }
For the details on $\mathbb Z/2$-homology covering graphs  we refer to~\cite[\S~2.3]{AGS}.

Given a finite connected graph $G$, we can define its $\mathbb Z/2$-homology covering graph $\widetilde{G}$ in the following way.

Choose a spanning tree
$T$ of $G$, i.e.,  (i) $T$ is a subgraph of $G$; (ii) $T$ is connected; (iii) $V(T)=V(G)$; (iv) there is no any loop in $T$. For example, a spanning tree $T_0$ of $G_0$ satisfies that $E(T_0)$ is the empty set and $V(T_0)=\{\Gamma\}$.

Let $S=E(G)\setminus E(T)$.
The vertices of $\widetilde{G}$ will be indexed by
$V(G)\times\mathcal{P}(S)$, the edges by $E(G)\times\mathcal{P}(S)$, where $\mathcal{P}(S)=\{Z:Z\subseteq S\}$.
An edge $(e,\tau)$, where $e\in E(G)$ between $x,y\in V(G)$,
$\tau\subset S$, connects
\begin{itemize}
    \item $(x,\tau)$ and $(y,\tau)$ if $e\notin S$,
    \item $(x,\tau)$ and $(y,\tau\triangle\{e\})$ if $e\in S$
          and $x\overset{e}{\to} y$, where $\tau\triangle\{e\}=\tau\setminus\{e\}\cup\{e\}\setminus \tau$.
\end{itemize}
Thus if $G$ is finite, then $\widetilde{G}$ is finite.
Then we have that Cayley
graph $G_{k+1}$ is a $\mathbb Z/2$-homology covering graph of $G_k$ for all  $k\in\omega$~(see  arguments before Proposition 4.3 of~\cite{AGS}). This implies that all  graphs $G_n$ are finite. 
\subsection{The proof of the main theorem}

A graph is 2-connected if every edge lies on a loop. All Cayley
graph $G_{n}$ are 2-connected. To see that, for any  edge $(u,s)\in E(G_n)$, suppose $u\neq u\overline{s}$, let $m>0$ with $s^m\Gamma_n=\Gamma_n$~(the $m$ exists since $\Gamma/\Gamma_n$ is finite), so $(u,s)$ lies on  the loop $(u,(u,s),u\overline{s},(u\overline{s},s),u\overline{ss}),\cdots,u)$. 
\begin{definition}
   A pair $(G,G')$ is said to be a $\mathbb{Z}/2$-pair, if $G'$ is a finite 2-connected graph
and
   $G$ is  $\mathbb Z/$2-homology cover $G'$.
\end{definition}
According to the previous discussion, we can see that
$(G_{k+1},G_{k})$ is a $\mathbb{Z}/2$-pair.

Let \(G\) be a finite graph. A \emph{wall} (or a \emph{cut}) on \(G\)
is a set of edges of \(G\), such that removing them from \(G\)
separates \(G\) into exactly two connected components.
We shall refer to the components as to \emph{half-spaces}
associated to the wall.

A \emph{wall structure} \(W\) on a graph \(G\) is a set of walls
on \(G\), such that each edge is contained in exactly one wall
from \(W\).

We say that a wall \(w\) \emph{separates} two vertices of \(G\),
if they reside in different half-spaces associated to \(w\).

Given a wall structure \(W\) on \(G\), we denote by \(d_W(x,y)\)
the number of walls in \(W\) separating the vertices \(x\) and \(y\)
of \(G\). We call the \emph{wall metric} associated to the wall
structure \(W\).
Let $\{w^1,w^2,\cdots, w^m\}$ be a nonrepetitive enumeration of all elements of $W$. For each $m$, fix a half-space of  $C^{m}$ associated to $w^m$, then 
$$d_W(x,y)=\sum_{m=1}^{m}|1_{C^m}(x)-1_{C^m}(y)|.$$
$1_{C^m}(x)=1,$ if $x\in C^m$; $1_{C^m}(y)=0,$ if $y\notin C^m$.
\begin{lemma}\label{lemma gap}
For each $n\geq 1,$ there is a wall structure \(W
_n\) on \(G_n\) such that
$$
 \min\{d_n(u,v),\operatorname{girth}(G_{n-1})\}
 \leq d_{W_n}(u,v)\leq d_n(u,v).
$$
\end{lemma}
\begin{proof}
 $(G_n,G_{n-1})$ is  a $\mathbb{Z}/2$-pair.
 Define a map $\pi: G_n\to G_{n-1}$ with, for $u=g\Gamma_n$,
 $\pi(u)=g\Gamma_{n-1}$.
 For an edge $e=(u,s)\in E(G_{n-1})$, let $w_e=\pi^{-1}(e)=\{(g\Gamma_{n},s):g\Gamma_{n-1}=u\}$.
Then denote $W_n=\{w_e: e\in E(G_{n-1})\}.$ Then $W_n$ is a wall structure on $G_n$ as required~(see Lemma 3.3 and Proposition 3.11 of~\cite{AGS}).
\end{proof}
Define \[
 r_n=\min\{|g|:g\in\Gamma_n\setminus\{\emptyset\}\}.
\]These minima exist; for example, $a^{2^n}\in\Gamma_n$.
\begin{lemma}
\(\bigcap_n\Gamma_n=\{1\}\), \(\girth(G_n)\to+\infty\) and $ r_n\to+\infty$, where \[
 r_n=\min\{|g|:g\in\Gamma_n\setminus\{\emptyset\}\}.
\]
\end{lemma}
\begin{proof}
  \cite[Lemmas 4.1 and 4.4]{AGS} show that \(\bigcap_n\Gamma_n=\{\emptyset\}\), and \(\girth(G_n)\to+\infty\). Note that $\{g\in\Gamma:|g|<r\}$ is finite for any real number $r>0$. Suppose $ r_n\nrightarrow+\infty$. We can find some $g\neq \emptyset\in \bigcap_n \Gamma_n$. This is a contradiction.
\end{proof}

Choose strictly increasing \(n_k\ge1\) such that
$$
 r_{n_k}\ge 2^{k+2},\qquad \girth(G_{n_k-1})\ge 2^k
 \qquad(k\ge1).
$$
 The natural maps
$
\pi_k:Q_{n_{k+1}}\longrightarrow Q_{n_k},\qquad
\pi_k(g\Gamma_{n_{k+1}})=g\Gamma_{n_k},
$
are well-defined surjective homomorphisms because
$\Gamma_{n_{k+1}}\subseteq\Gamma_{n_k}$.  Define
$$K=\left\{(x_k)_{k\geq1}\in\prod_{k\geq1}Q_{n_k}:
\pi_k(x_{k+1})=x_k\text{ for every }k\geq1\right\}.$$
Each quotient has the discrete topology.  
Hence $K$ is a compact metrizable group.

Write $\pi_k:K\to Q_{n_k}$ for the coordinate projection as $\pi_k(x)=x_k$ for $x=(x_k)_{k\geq 1}\in K$.
The map
$$
\iota:\Gamma\longrightarrow K,\qquad
\iota(g)=(g\Gamma_{n_k})_{k\geq1},
$$
is a homomorphism.  It is injective, since $\bigcap_n \Gamma_n=\{\emptyset\}$. Every $\pi_k$ is surjective.
Define
$$
xFy
\quad\Longleftrightarrow\quad
y=x\iota(g)\text{ for some }g\in\Gamma.
$$
Since $F=\bigcup_{g\in \Gamma}\{(x,y):y=x\iota(g)\}$, $F$ is countable Borel equivalence relation.

The right translation action is free: $x\iota(g)=x$ implies
$\iota(g)=1_{K}$, hence $g=\emptyset=1_{\Gamma}$.  Let $\mu$ be normalized Haar measure~(see Definition A5.1 and Theorem A5.2 of~\cite{HM13})
on $K$.  Then $\mu$ is a probability measure, and $\mu(Bh)=\mu(B)$ for any $h\in K$ and any Borel set $B\subseteq K$.  

A countable group $\Lambda$ is {\it amenable} if there is a left-invariant finitely additive
probability measure $\tau$ on $\Lambda$. $\mathbb F_2$ is not amenable~(see~\cite[Proposition 7.4.4]{gao}). 

Let $X$ be a Polish space. A Borel equivalence relation
$E$ on $X$ is {\it{hyperfinite}} if there are finite Borel
equivalence relations $E_n$, $n\in\omega$, with
$E_n\subseteq E_{n+1}$ for all $n$, such that
$E=\bigcup_n E_n$. By \cite[Theorem 7.2.3]{gao}, for any countable Borel equivalence relation $E$, the $E$ is hyperfinite iff $E\leq_B E_0$. 

\begin{lemma}\label{lem:free-group-nonhyperfinite}

The equivalence relation $F$
is not hyperfinite. Thus
$E_0<_B F.$
\end{lemma}
\begin{proof}
  Note that $\Gamma=\mathbb F_2$. We define a Borel action $\Gamma$ of $K$ as: $g\cdot x=x\iota(g)^{-1}$ for $g\in \Gamma,x\in K$. Then we have $E_{\Gamma}^K=F$ and $\mu(B)=\mu(g\cdot B)=\mu(B\iota(g)^{-1})$ holds for Borel set $B\subseteq K$ and $g\in \Gamma$. This implies that $\mu$ is $\Gamma$-invariant. Suppose $E$ is hyperfinite, then $F$ is $\mu$-amenable~(see Page 171 of~\cite{gao}). By Theorem 7.4.8 $\mathbb F_2$ is amenable. This is a contradiction.
  
  Any countable smooth  equivalence relation is hyperfinite. Again by Theorem 6.3.1 of~\cite{gao}, we have $E_0<_B F.$
\end{proof}
\begin{lemma}
 $ F<_B \mathbb R^{\mathbb N}/{\ell^1}.$
\end{lemma}
\begin{proof}
Let $\{w^{k,1},w^{k,2},\cdots, w^{k,m_k}\}$ be a nonrepetitive enumeration of all elements of $W_{n_k}$.
\[
\qquad M_0=0,\qquad M_k=m_1+\cdots+m_k.
\]
For any $i,j$, fix a half-space of  $C^{k,j}$ associated to $w^{k,j}$. Define $\theta:K\to \mathbb{R}^{\mathbb N}.$
For \(x=(x_k)_{k\ge1}\in K\),
\[
\theta(x)({M_{k-1}+j})
   =2^{-k}\times1_{C^{k,j}}(x_k)
\qquad(1\leq j\leq m_k).
\]
We have
\begin{equation}\label{sum}
 \sum_{i\ge1}|\theta(x)(i)-\theta(y)(i)|
   =\sum_{k\ge1}2^{-k}d_{W_{n_k}}(x_k,y_k).
\end{equation}
If \(y=x\iota(g)\), then \(d_{n_k}(x_k,y_k)\le |g|\) for every \(k\).
By Lemma \ref{lemma gap}, the sum is at most \(|g|\).
The sequences $\theta(x)$ and $\theta(y)$
are $\mathbb R^{\mathbb N}/{\ell^1}$-equivalent.

Note that 
$$ r_{n_k}\ge 2^{k+2},\qquad \girth(G_{n_k-1})\ge 2^k
 \qquad(k\ge1).$$
Conversely, suppose the sum (\ref{sum}) is finite. So
\(d_{W_{n_k}}(x_k,y_k)<2^k\leq \girth(G_{n_k-1})\) for all sufficiently large \(k\).
By Lemma~\ref{lemma gap}, \(d_{n_k}(x_k,y_k)=d_{W_{n_k}}(x_k,y_k)<2^k\).
Choose a shortest representative \(g_{k+1}\in\Gamma\) of \(x_{k+1}^{-1}y_{k+1}\) with $g_{k+1}\Gamma_{n_{k+1}}=x_{k+1}^{-1}y_{k+1}$. Then $\pi_k(g_{k+1}\Gamma_{n_k})=g_{k+1}\Gamma_{n_{k}}=x_{k}^{-1}y_{k}=g_{k}\Gamma_{n_{k}}.$
So
$g_{{k}}^{-1}g_{k+1}\in\Gamma_{n_{k}}.$
While for all sufficiently large \(k\),
\[
 |g_k^{-1}g_{k+1}|
 \le |g_k|+|g_{k+1}|
 <2^k+2^{k+1}<2^{k+2}\le r_{n_k}.
\]
The elements \(g_k\) therefore equal one fixed \(g\in\Gamma\) for all
large \(k\). Projecting to every earlier level gives
\(y_k=x_k(g\Gamma_{n_k})\) for every \(k\). Hence \(y=x\iota(g)\).
This proves \(x\,F\,y\) if and only if \(\theta(x)\,\mathbb R^{\mathbb N}/{\ell^1}\,\theta(y)\).

By \cite[Corollary 10.5.3]{gao} $\mathbb R^{\mathbb N}/{\ell^1}\nleq_B E$.
\end{proof}
Thus we have
\begin{theorem}
There is a countable Borel equivalence relation $F$ such that $E_0<_B F<_B\mathbb R^{\mathbb N}/l^1$.
\end{theorem}

\section*{AI methodology}
The author found the counterexample~(equivalence relation $F$) of the main theorem with the help of AI. The author write down the proof.


\begin{thebibliography}{3}
\bibitem{AGS} G. Arzhantseva, E. Guentner and J. \v Spakula,
\emph{Coarse non-amenability and coarse embeddings},
Geom. Funct. Anal. \textbf{22} (2012), 22--36.

\bibitem{gao} S. Gao, Invariant Descriptive Set Theory, Monographs and Textbooks in Pure and Applied Mathematics, vol. 293, CRC Press, 2009.

\bibitem {Gross} J.L. Gross, T.W. Tucker, Topological Graph Theory, Wiley interscience series in discrete mathematics and optimization, New York, 1987.


\bibitem{l1} G. Hjorth, A. S. Kechris, {\it New Dichotomies for Borel Equivalence Relations},  The Bulletin of Symbolic Logic, 3(1997), 329–346.

\bibitem{cou}
G. Hjorth, Actions by the classical Banach spaces, Journal of Symbolic Logic, 65 (2000), 392–420.

\bibitem{HM13} K.H. Hofmann, S.A. Morris, The Structure of Compact Groups, De Gruyter Studies in Mathematics, vol. 25, De Gruyter, 2013.
    
\bibitem{KEchris} A.S. Kechris, Classical Descriptive Set Theory, Graduate Texts in Mathematics, vol. 156, Springer-Verlag, 1995.
\bibitem{hypersmooth} A. S. Kechris, A. Louveau, {\it The classification of hypersmooth Borel equivalence relations}, Journal of the American Mathematical Society, 10 (1997), 215–242.



\end{thebibliography}
\end{document}